\documentclass[fleqn,preprint,3p,a4paper]{elsarticle}

\usepackage{amssymb}
\usepackage{amsmath}
\usepackage{amsthm}
\usepackage{enumitem}
\usepackage{hyperref}
\usepackage{microtype}

\newtheorem{theorem}{Theorem}[section]
\newtheorem{proposition}[theorem]{Proposition}
\newtheorem{lemma}[theorem]{Lemma}

\theoremstyle{definition}
\newtheorem{definition}[theorem]{Definition}

\newtheorem{remark}[theorem]{Remark}
\newtheorem{question}[theorem]{Question}

\newcommand{\PS}{\mathsf{P}_{S}}
\newcommand{\K}{\mathcal{K}}
\newcommand{\Irrc}{\operatorname{Irr}_{c}}
\newcommand{\BoxU}{\mathord{\Box}}
\newcommand{\DiamondU}{\mathord{\Diamond}}
\newcommand{\cl}{\operatorname{cl}}
\newcommand{\sat}{\mathord{\uparrow}}

\begin{document}
\begin{frontmatter}

\title{A Counterexample Concerning the Smyth Power Space and Well-Filtered Determined Spaces}

\author[M. Bao]{Meng Bao}
\ead{mengbao95213@163.com}
\address[M. Bao]{School of Mathematics, Suqian University, Suqian 223800, China}

\author[X. Wen]{Xinpeng Wen\corref{mycorrespondingauthor}}
\cortext[mycorrespondingauthor]{Corresponding author.}
\ead{wenxinpeng2009@163.com}
\address[X. Wen]{College of Mathematics and Information, Nanchang Hangkong University, Jiangxi 330063, China}

\begin{abstract}
We construct a $T_{1}$ Rudin space $X$ whose Smyth power space
$\PS(X)$, equipped with the Vietoris topology, is not a
well-filtered determined space. In particular, this gives a negative
answer to Question~8.6 of Xu, Shen, Xi, and Zhao. The construction
uses the separately open topology on
$[0,1]\times\mathbb{N}$. The proof proceeds by identifying a
closed irreducible subspace of $\PS(X)$ which is well-filtered but
not sober.
\end{abstract}


\end{frontmatter}

\section{Introduction}

Power constructions are central in domain theory and non-Hausdorff
topology. In particular, the Smyth power space, equipped with the
upper Vietoris topology, provides a natural construction from a
topological space to a space of nonempty compact saturated subsets.
It is therefore natural to ask which topological properties are
preserved by this construction.

The notion of a well-filtered determined space (briefly, a WD space) and a Rudin space
was introduced and studied by Xu, Shen, Xi, and Zhao in 2020. They posed the following question \cite{Xu-Shen-Xi-Zhao-2020}. 

\begin{question}\label{SmythWDquestion} Is the Smyth power space $P_S(X)$ of a well-filtered determined $T_0$ space $X$ again well-filtered determined?
\end{question}

In this paper, we construct a $T_{1}$ Rudin space $X$
such that $\PS(X)$, endowed with the upper Vietoris topology, is
not a WD space, which gives a negative answer to Question \ref{SmythWDquestion}.

The proof is based on the separately open topology on
$[0,1]\times\mathbb N$. We consider the closed subspace $A$ of
$\PS(X)$ consisting of all compact subsets whose projection onto
$[0,1]$ is the whole interval. We show that $A$ is irreducible
and has no generic point, while at the same time it is well-filtered.
The latter property is obtained by proving that certain subspaces
$A_G$, consisting of compact sets contained in a fixed compact
subset $G$ of $X$, are sober. These facts imply that $\PS(X)$
cannot be a WD space.

\section{Preliminaries and the construction}

For a \(T_{0}\) space \(Y\), let \(\K(Y)\) denote the collection of all
nonempty compact saturated subsets of \(Y\). The Smyth power space
\(\PS(Y)\) is the set \(\K(Y)\) endowed with the upper Vietoris
topology. A subbasis (and, equivalently, a basis) for this topology
consists of the sets
$  \BoxU U=\{K\in\K(Y):K\subseteq U\}$, where $U\subseteq Y$ is open.
The specialization order on \(Y\) is defined by
\(x\leq y\) if and only if \(x\in\cl\{y\}\). The saturated subsets
of \(Y\) are precisely the upper sets for this order. The
specialization order on \(\PS(Y)\) is reverse inclusion:
$K\leq L \Longleftrightarrow  K\supseteq L.$
In particular, if \(Y\) is \(T_{1}\), every subset of \(Y\) is
saturated.

\begin{definition}[\cite{Xu-Shen-Xi-Zhao-2020}]
A nonempty family \(\mathcal{F}\subseteq\K(Y)\) is called
\emph{filtered} if, for every \(K_{1},K_{2}\in\mathcal{F}\),
there is \(K_{3}\in\mathcal{F}\) such that
\(K_{3}\subseteq K_{1}\cap K_{2}\). A space \(Y\) is
\emph{well-filtered} if, whenever \(\mathcal{F}\subseteq\K(Y)\)
is filtered and \(U\subseteq Y\) is open, the implication
$  \bigcap_{K\in\mathcal{F}}K\subseteq U
 \Longrightarrow
  K\subseteq U\ \text{for some }K\in\mathcal{F}$
holds.
\end{definition}

Throughout, irreducible closed sets are required to be nonempty.

\begin{definition}[\cite{Xu-Shen-Xi-Zhao-2020}]
A \(T_{0}\) space \(Y\) is called a \emph{well-filtered determined
space} (or a \emph{WD space}) if, for every irreducible closed subset
\(C\) of \(Y\), every well-filtered \(T_{0}\) space \(Z\), and every
continuous map \(f:Y\to Z\), there exists \(z\in Z\) such that
$  \cl_{Z}(f[C])=\cl_{Z}\{z\}.$
\end{definition}

\begin{definition}[\cite{Xu-Shen-Xi-Zhao-2020}]
A nonempty irreducible closed subset \(C\) of a space \(Y\) is called
a \emph{Rudin set} if there exists a filtered family
\(\mathcal{F}\subseteq\K(Y)\) such that \(C\) is a minimal closed
subset of \(Y\) meeting every member of \(\mathcal{F}\). A space is
called a \emph{Rudin space} if each of its nonempty irreducible
closed subsets is a Rudin set.
\end{definition}

We now define the space used in the counterexample. Let
\(B=[0,1]\) with its usual topology, and let \(\mathbb{N}\) carry the
cofinite topology. Put \(X=B\times\mathbb{N}\), and equip \(X\) with
the separately open topology: a subset \(U\subseteq X\) is open if
and only if
\[
  U^{n}=\{b\in B:(b,n)\in U\}
  \quad\text{and}\quad
  U_{b}=\{n\in\mathbb{N}:(b,n)\in U\}
\]
are open in \(B\) and \(\mathbb{N}\), respectively, for every
\(n\in\mathbb{N}\) and \(b\in B\).

Both coordinate projections are continuous. Since both factors are
\(T_{1}\), the space \(X\) is \(T_{1}\). Each horizontal row
\(B\times\{n\}\), with its subspace topology, is homeomorphic to
\(B\), and each vertical fibre \(\{b\}\times\mathbb{N}\) has the
cofinite topology. Indeed, the traces of open subsets of \(X\) on
these rows and fibres are open in the corresponding factors; the
converse follows by considering the coordinate slices in the
definition of the separately open topology.

Let \(p:X\to B\) be the first-coordinate projection.

\begin{proposition}\label{prop:X-rudin}
The space \(X\) is a Rudin space. Consequently, \(X\) is a WD space.
\end{proposition}

\begin{proof}
Let \(C\) be an irreducible closed subset of \(X\). Since \(p\) is
continuous, \(p[C]\) is irreducible as a subset of \(B\). The space
\(B\) is Hausdorff, and every nonempty irreducible subset of a
Hausdorff space consists of a single point. Hence there is
\(b\in B\) such that \(p[C]=\{b\}\), so
\(C\subseteq\{b\}\times\mathbb{N}\).

The subspace topology on this fibre is cofinite. Its nonempty
irreducible closed subsets are exactly its singletons and the whole
fibre: every proper closed subset of a cofinite space is finite,
and a finite \(T_{1}\) space has no irreducible closed subsets other
than singletons. Thus \(C\) is either a singleton or the whole
vertical fibre.

A singleton is a Rudin set, witnessed by the family consisting of
the singleton itself. We show that the whole fibre
$ C_{b}=\{b\}\times\mathbb{N}$
is also a Rudin set. Consider the family of compact saturated
sets $
  K_{m}=\{b\}\times\{n\in\mathbb{N}:n\geq m\}$, for any $ m\in\mathbb{N}.
$
Each \(K_m\) is compact, since it is an open subset of the
cofinite space \(\{b\}\times\mathbb{N}\), and it is saturated
because \(X\) is \(T_{1}\). The family \(\{K_m:m\in\mathbb N\}\)
is filtered.
 Moreover, every closed subset of the
cofinite fibre which meets every \(K_m\) must be the whole fibre:
a proper closed subset is finite and therefore misses a sufficiently
far tail. Thus \(C_b\) is the minimal closed set meeting every
member of this filtered family, which is the Rudin-set condition.
We have proved that every irreducible closed subset of \(X\) is a
Rudin set. Hence \(X\) is Rudin. By
\cite[Proposition~6.2]{Xu-Shen-Xi-Zhao-2020}, every Rudin space is a WD
space, and the second assertion follows.
\end{proof}

\section{A closed subspace of compact sets with full projection}

Define
$  A=\{K\in\PS(X):p[K]=B\},$
and give \(A\) the subspace topology inherited from \(\PS(X)\).

\begin{lemma}\label{lem:A-closed}
The subspace \(A\) is closed in \(\PS(X)\).
\end{lemma}

\begin{proof}
Suppose \(K\in\PS(X)\setminus A\). Then there is \(b\in B\) such
that \(b\notin p[K]\). Consequently,
$
  K\subseteq p^{-1}(B\setminus\{b\}).
$
Since \(B\setminus\{b\}\) is open in \(B\), the set
\(\BoxU p^{-1}(B\setminus\{b\})\) is an open neighbourhood of
\(K\) in \(\PS(X)\). It is disjoint from \(A\). Thus the complement
of \(A\) is open, and \(A\) is closed.
\end{proof}

\begin{lemma}\label{lem:A-irreducible}
The space \(A\) is nonempty and irreducible, but \(A\), considered
as a closed subset of itself, has no generic point.
\end{lemma}

\begin{proof}
Every horizontal row \(B\times\{n\}\) is a compact subset of \(X\)
and has projection \(B\); hence it is a point of \(A\). In
particular, \(A\) is nonempty.

We first establish the following characterization: for every open
subset \(U\) of \(X\),
\[
  A\cap\BoxU U\neq\varnothing
  \quad\Longleftrightarrow\quad p[U]=B.                 \tag{2}
\]

The forward implication is immediate. For the converse, suppose
that \(p[U]=B\). Then the family \(\{U^n:n\in\mathbb N\}\) is an
open cover of the compact space \(B\). By compactness and
regularity of \(B\), there are finitely many closed subsets
\(F_1,\ldots,F_r\) covering \(B\), and indices
\(n_1,\ldots,n_r\in\mathbb N\), such that
\(F_i\subseteq U^{n_i}\) for each \(i\). To see this finite
closed refinement explicitly, for every \(b\in B\) choose an
index \(n(b)\) with \(b\in U^{n(b)}\), and then choose an open
neighbourhood \(V_b\) of \(b\) whose closure is contained in
\(U^{n(b)}\). A finite number of the \(V_b\)'s cover \(B\);
their closures give the required \(F_i\)'s.

Now put $ K=\bigcup_{i=1}^{r}\bigl(F_i\times\{n_i\}\bigr).$
Each \(F_i\times\{n_i\}\) is compact in \(X\), so \(K\) is compact.
Also \(K\subseteq U\) and \(p[K]=B\). Since \(X\) is \(T_1\), \(K\)
is saturated. Thus \(K\in A\cap\BoxU U\), proving (2).

To prove irreducibility, let \(U,V\subseteq X\) be open and suppose
that both \(A\cap\BoxU U\) and \(A\cap\BoxU V\) are nonempty.
By (2), \(p[U]=p[V]=B\). For every \(b\in B\), the sets \(U_b\)
and \(V_b\) are nonempty open subsets of the cofinite space
\(\mathbb N\). Any two nonempty open subsets of an infinite
cofinite space intersect. Hence \(U_b\cap V_b\neq\varnothing\)
for every \(b\), which gives \(p[U\cap V]=B\). Applying (2) again,
$
  A\cap\BoxU(U\cap V)\neq\varnothing.
$
Since \(\BoxU(U\cap V)=\BoxU U\cap\BoxU V\), every two nonempty
basic open subsets of \(A\) intersect. This is precisely the
irreducibility of \(A\).

Finally, suppose that \(K_{*}\in A\) were a generic point of the
irreducible closed set \(A\). In any \(T_{0}\) space, a point is
generic for the whole space precisely when its closure is the whole
space. Equivalently, every point of \(A\) lies above \(K_*\) in the
specialization order of \(A\). The specialization order on
\(\PS(X)\) is reverse inclusion, so this would imply
\(K_{*}\subseteq K\) for every \(K\in A\). But two distinct
horizontal rows are disjoint members of \(A\), and \(K_{*}\) is
nonempty. This is impossible. Therefore \(A\) has no generic point.
\end{proof}

\begin{lemma}\label{lem:compact-support}
Every compact subset \(G\) of \(X\) is contained in the union of
finitely many horizontal rows and finitely many vertical fibres.
\end{lemma}

\begin{proof}
Suppose, to the contrary, that no such finite collection covers
\(G\). We recursively choose points
\((b_j,n_j)\in G\) so that the \(b_j\)'s are pairwise distinct and
the \(n_j\)'s are pairwise distinct. At each finite stage, the
previously chosen rows and fibres form a finite union. By the
assumption, this union does not cover \(G\), so another point can
be chosen outside it.

Let $D=\{(b_j,n_j):j\in\mathbb N\}.$
Every subset \(D'\subseteq D\) meets each horizontal row and each
vertical fibre in at most one point. Therefore every horizontal
section of \(D'\) is either empty or a singleton, and is closed in
\(B\); every vertical section is either empty or a singleton, and
is closed in the cofinite space \(\mathbb N\). By the definition of
the separately open topology, the complement of \(D'\) is open.
Thus every subset of \(D\) is closed in \(X\).

It follows that \(D\) is a closed discrete subspace of \(X\), and
also a closed subspace of \(G\). This contradicts compactness of
\(G\), since an infinite discrete space is not compact. The desired
finite covering property follows.
\end{proof}

\section{Sobriety of the subspaces bounded by a compact set}

For \(G\in A\), write $ A_G=\{K\in A:K\subseteq G\}.$

\begin{lemma}\label{lem:AG-sober}
For every \(G\in A\), the subspace \(A_G\) is sober.
\end{lemma}

\begin{proof}
By Lemma~\ref{lem:compact-support}, there are finite sets
\(F\subseteq\mathbb N\) and \(E\subseteq B\) such that $G\subseteq (B\times F)\cup(E\times\mathbb N).$
Set $  H=G\cap(B\times F),\quad
  G_b=G\cap p^{-1}(\{b\})\quad(\forall b\in B).$

The set \(H\) is closed in \(G\), because \(B\times F\) is closed
in \(X\). Moreover, \(H\cap G_b\) is finite for every \(b\in B\):
if \(b\notin E\), then \(G_b\subseteq B\times F\) and hence
\(H\cap G_b=G_b\), which has at most \(|F|\) points; if \(b\in E\),
the same conclusion follows from
\(H\subseteq B\times F\).

We first regard \(\PS(G)\) as a subspace of \(\PS(X)\). This
identification is legitimate because \(G\) and \(X\) are \(T_1\).
For a subset \(K\subseteq G\), compactness in \(G\) is equivalent
to compactness in \(X\). One direction follows from continuity of
the inclusion \(G\hookrightarrow X\). For the converse, any open
cover of \(K\) in \(G\) is obtained by intersecting \(G\) with open
subsets of \(X\); compactness of \(K\) in \(X\) therefore gives a
finite subcover in \(G\). Saturation is automatic in both spaces. Further, if \(U\) is open in \(X\), then the basic open set
of \(\PS(G)\) determined by \(U\cap G\) is exactly
\(\PS(G)\cap\BoxU U\). Thus the induced topology agrees with the
upper Vietoris topology on \(\PS(G)\), and \(\PS(G)\)  is naturally a
subspace of \(\PS(X)\).

We use the standard description of the sobrification \(G^{s}\) of
\(G\). Its underlying set is \(\Irrc(G)\), the set of nonempty
irreducible closed subsets of \(G\). For every open \(U\subseteq G\),
put $  \DiamondU U
  =\{C\in\Irrc(G):C\cap U\neq\varnothing\}.$
These sets form a basis for the topology of \(G^s\). The
specialization order on \(G^s\) is inclusion, and the canonical
embedding is
$\eta:G\longrightarrow G^s, (\eta(g)=\{g\}).$

Every \(C\in\Irrc(G)\) is contained in a unique nonempty fibre
\(G_b\). Indeed, the restriction \(p|_G:G\to B\) is continuous,
so its image of \(C\) is irreducible in the Hausdorff space \(B\)
and is therefore a singleton. Each \(G_b\) is closed in \(G\) and
has the cofinite subspace topology. If \(G_b\) is finite, its only
nonempty irreducible closed subsets are singletons. If \(G_b\) is
infinite, its nonempty irreducible closed subsets are its
singletons and \(G_b\) itself. Consequently, the points of \(G^s\)
not in \(\eta[G]\) are exactly the sets \(G_b\) for which \(G_b\)
is infinite. Such a \(b\) must belong to \(E\), since \(G_b\) is
finite whenever \(b\notin E\).

Define
$p^s:G^s\longrightarrow B$, $ p^s(C)=b$ $\text{if }C\subseteq G_b.$
This is well-defined by the uniqueness of the fibre. If \(V\subseteq B\)
is open, then
$
  (p^s)^{-1}(V)
   =\DiamondU\bigl((p|_G)^{-1}(V)\bigr),
$
so \(p^s\) is continuous. It also extends \(p|_G\), in the sense
that \(p^s\circ\eta=p|_G\).

The set \(\eta[H]\) is closed in \(G^s\). In fact, because every
fibre \(H\cap G_b\) is finite, no new point \(G_b\) of the
sobrification is contained in \(H\). Thus
\[
  \eta[H]
   =\{C\in\Irrc(G):C\subseteq H\}
   =G^s\setminus\DiamondU(G\setminus H).
                                                               \tag{3}
\]
The last expression is closed, as required.

We next prove a lifting assertion for compact saturated subsets of
\(G^s\). Let \(L\in\K(G^s)\) satisfy \(p^s[L]=B\). If \(b\notin E\),
then \(G_b\) is finite and is contained in \(H\). Hence every point
of \(G^s\) lying over \(b\) belongs to \(\eta[H]\). Since \(p^s[L]=B\),
it follows that $B\setminus E\subseteq p^s[L\cap\eta[H]].$
The set \(L\cap\eta[H]\) is compact: \(L\) is compact and
\(\eta[H]\) is closed in \(G^s\). Its continuous image under \(p^s\)
is therefore compact, and hence closed in the Hausdorff space \(B\).
Since \(E\) is finite and \(B=[0,1]\) has no isolated points,
\(B\setminus E\) is dense in \(B\). We conclude that
\[
  p^s[L\cap\eta[H]]=B.                                      \tag{4}
\]

Let \(K=\eta^{-1}[L]\), where the inverse image is taken under the
embedding \(\eta\). Equation~(4) implies \(p[K]=B\). We claim that
\(K\) is compact in \(G\). The subset \(K\cap H\) corresponds under
\(\eta\) to \(L\cap\eta[H]\), and is therefore compact. On the other
hand,
$
  K\setminus H
  \subseteq\bigcup_{b\in E}(K\setminus H)\cap G_b.
$
This is a finite union. Each set on the right is a subset of a
cofinite space and is therefore compact. Thus \(K\setminus H\) is
compact, and consequently \(K=(K\cap H)\cup(K\setminus H)\) is
compact. Since \(G\) is \(T_1\), \(K\) is saturated; together with
\(p[K]=B\), this gives \(K\in A_G\).

We now show that
\[
  L=\sat\eta[K].                                             \tag{5}
\]
The inclusion \(\sat\eta[K]\subseteq L\) follows because \(L\)
is saturated and contains \(\eta[K]\). For the reverse inclusion,
every point of \(L\) which belongs to \(\eta[G]\) is already in
\(\eta[K]\). Any point of \(L\setminus\eta[G]\) has the form
\(G_b\) for some \(b\in E\). By (4), there is a point
\(\eta(g)\in L\cap\eta[H]\) over the same \(b\). Hence
\(g\in K\) and \(\eta(g)=\{g\}\subseteq G_b\). Since the
specialization order on \(G^s\) is inclusion, this says
\(G_b\in\sat\eta[K]\). This proves (5).

It remains to identify \(A_G\) with a closed subspace of
\(\PS(G^s)\). Define
$
  j:\PS(G)\longrightarrow\PS(G^s)$, $j(K)=\sat\eta[K].
$
This map is well-defined. Indeed, \(\eta[K]\) is compact as the
continuous image of a compact set, and the saturation of a compact
subset is compact. Since \(G\) is \(T_1\) and the specialization
order on \(G^s\) is inclusion, we also have
\(\eta^{-1}[j(K)]=K\), so \(j\) is injective.

For every open subset \(U\) of \(G\), the set \(\DiamondU U\) is
open in \(G^s\), and
$
  j^{-1}\bigl(\BoxU(\DiamondU U)\bigr)=\BoxU U.
$
To verify this equality, observe that
\(\sat\eta[K]\subseteq\DiamondU U\) holds exactly when
\(K\subseteq U\): one implication follows by considering the
principal points \(\eta(g)\), and the other follows because every
irreducible closed set above \(\eta(g)\) contains \(g\). These
sets form bases for the respective upper Vietoris topologies.
Therefore \(j\) is a topological embedding.

Moreover,
$
  p^s[j(K)]=p[K]$ $(\forall K\in\PS(G)),
$
because every irreducible closed set in \(\sat\eta[K]\) lies in
the same fibre as some point of \(K\). Combining this identity with
the lifting assertion (5), we obtain
\[
  j[A_G]
   =\{L\in\PS(G^s):p^s[L]=B\}.                               \tag{6}
\]
The right-hand side is closed in \(\PS(G^s)\). Indeed, its
complement is
$
  \bigcup_{b\in B}
  \BoxU\bigl((p^s)^{-1}(B\setminus\{b\})\bigr),
$
which is open. By the theorem of Heckmann and Keimel
\cite[Theorem~3.13]{Heckmann-Keimel-2013}, the Smyth power space of a
sober space is sober; in particular, \(\PS(G^s)\) is sober.
Every closed subspace of a sober space is sober. It follows from
(6) and the fact that \(j\) is an embedding that \(A_G\) is sober.
\end{proof}

\section{Well-filteredness and the conclusion}

\begin{lemma}\label{lem:A-wf}
The space \(A\) is well-filtered.
\end{lemma}

\begin{proof}
Let \(\{\mathcal{K}_i:i\in I\}\) be a nonempty  filtered  family of nonempty compact
saturated subsets of \(A\), and let \(U\) be
open in \(A\). Assume that
\[
  \bigcap_{i\in I}\mathcal{K}_i\subseteq U.                            \tag{7}
\]
Fix \(i_0\in I\), and put
$
  J=\{i\in I:\mathcal{K}_i\subseteq \mathcal{K}_{i_0}\}.
$
The family \(\{\mathcal{K}_j:j\in J\}\) is nonempty and filtered.
Furthermore,
\[
  \bigcap_{j\in J}\mathcal{K}_j=\bigcap_{i\in I}\mathcal{K}_i.                   \tag{8}
\]
Indeed, the inclusion from right to left is immediate. Conversely,
for each \(i\in I\), filteredness gives \(j\in I\) such that
\(\mathcal{K}_j\subseteq \mathcal{K}_i\cap \mathcal{K}_{i_0}\); this \(j\) belongs to \(J\).
Thus membership in every \(\mathcal{K}_j\), \(j\in J\), implies membership
in every \(\mathcal{K}_i\).

Consider the subset $G=\bigcup_{K\in \mathcal{K}_{i_0}}K$ of \(X\).
We claim that \(G\) is compact. Let \(\mathcal U\) be an open
cover of \(G\) in \(X\). For every \(K\in \mathcal{K}_{i_0}\), compactness
of \(K\) yields a finite subfamily of \(\mathcal U\) whose union,
denoted by \(U_K\), contains \(K\). The corresponding Vietoris
open sets \(\BoxU U_K\cap A\) cover \(\mathcal{K}_{i_0}\). Since \(\mathcal{K}_{i_0}\)
is compact as a subset of \(A\), finitely many of them,
say those corresponding to \(K_1,\ldots,K_m\), cover \(\mathcal{K}_{i_0}\).
We then have
$
  G=\bigcup_{K\in K_{i_0}}K
    \subseteq U_{K_1}\cup\cdots\cup U_{K_m}.
$
The right-hand side is a finite union of finite unions of members
of \(\mathcal U\). Hence \(\mathcal U\) has a finite subcover of
\(G\), proving that \(G\) is compact.

Since \(\mathcal{K}_{i_0}\) is nonempty, choose \(K\in \mathcal{K}_{i_0}\). By the
definition of \(A\), \(p[K]=B\), and therefore \(p[G]=B\).
As \(X\) is \(T_1\), \(G\) is saturated. Thus \(G\in A\).

For every \(j\in J\), we have \(\mathcal{K}_j\subseteq \mathcal{K}_{i_0}\), and hence
\(\mathcal{K}_j\subseteq A_G\). The set \(\mathcal{K}_j\), considered as a subset of
\(A_G\), is compact because the subspace topology on \(K_j\) is
unchanged. It is also saturated in \(A_G\): the specialization
order on a subspace is the restriction of the specialization
order of the ambient space, and the restriction of an upper set
to a subspace is again an upper set.

By Lemma~\ref{lem:AG-sober}, \(A_G\) is sober. A sober space is
well-filtered (see \cite[Remark~3.14(2)]{Heckmann-Keimel-2013}).
The set \(U\cap A_G\) is open in \(A_G\), and (7)--(8) imply
$
  \bigcap_{j\in J}\mathcal{K}_j\subseteq U\cap A_G.
$
Applying well-filteredness in \(A_G\), we obtain some \(j\in J\)
such that
$
  \mathcal{K}_j\subseteq U\cap A_G\subseteq U.
$
This proves that \(A\) is well-filtered.
\end{proof}

\begin{theorem}\label{thm:main}
There exists a \(T_{1}\) Rudin space \(X\) such that its Smyth power
space \(\PS(X)\), endowed with the Vietoris topology, is not a WD
space.
\end{theorem}

\begin{proof}
Take \(X=[0,1]\times\mathbb N\) with the separately open topology
constructed in Section~1. By Proposition~\ref{prop:X-rudin}, \(X\)
is a \(T_1\) Rudin space. Let \(A\) be the subspace of \(\PS(X)\)
consisting of all compact saturated sets whose projection onto
\([0,1]\) is the whole interval.

By Lemma~\ref{lem:A-closed}, \(A\) is closed in \(\PS(X)\).
Lemma~\ref{lem:A-irreducible} shows that \(A\) is a nonempty
irreducible closed subspace with no generic point. On the other
hand, Lemma~\ref{lem:A-wf} shows that \(A\) is well-filtered.

Suppose that \(\PS(X)\) were a WD space. By
\cite[Proposition~6.27]{Xu-Shen-Xi-Zhao-2020}, every closed subspace of a
WD space is again a WD space. Hence \(A\) would be a WD space.
Since \(A\) is well-filtered, the characterization
\cite[Theorem~6.6]{Xu-Shen-Xi-Zhao-2020} would then imply that \(A\) is
sober. This contradicts Lemma~\ref{lem:A-irreducible}, which
exhibits a nonempty irreducible closed subset of \(A\) without a
generic point. Therefore \(\PS(X)\) is not a WD space.
\end{proof}

\begin{remark}
The construction also gives a negative answer to the question of
whether the Smyth power space preserves the Rudin property.
Indeed, every Rudin space is a WD space, whereas the Smyth power
space constructed above is not a WD space. Thus it cannot be
Rudin.
\end{remark}

\section{Declaration of generative AI and AI-assisted technologies}

During the preparation of this manuscript, the authors used ChatGPT to assist with the review of mathematical arguments, language refinement, consistency checks, and final submission review.
The authors subsequently reviewed and revised the AI-assisted content and accept full responsibility for the published article.

\end{document}